\documentclass[12pt, reqno]{amsart}
\usepackage{amsmath,amsfonts,amsbsy,amsgen,amscd,mathrsfs,amssymb,amsthm}
\usepackage[usenames,dvipsnames]{xcolor}
\usepackage[bookmarks=true,
bookmarksnumbered=true, breaklinks=true,linkcolor=blue, citecolor=purple,
pdfstartview=FitH, hyperfigures=false,
plainpages=false, naturalnames=true,
colorlinks=true,pagebackref=true,
pdfpagelabels]{hyperref}
\hypersetup{pdftitle={ },pdfauthor={ }}
\usepackage[a4paper,margin=1in]{geometry}
\usepackage{setspace}
\usepackage{amsmath}
\usepackage{enumerate} 
\allowdisplaybreaks[4]
\numberwithin{equation}{section}
\newtheorem{theorem}{Theorem}[section]
\newtheorem{lemma}[theorem]{Lemma}
\newtheorem{corollary}[theorem]{Corollary}
\newtheorem{remark}[theorem]{Remark}

\title[Brunn-Minkowski inequality for anisotropic $p$-torsional rigidity]{Brunn-Minkowski inequality for anisotropic $p$-torsional rigidity}

\author{Chao Li}
\address{Chao Li:
School of Mathematics and Statistics, Ningxia University, Yinchuan, Ningxia, 750021, China.}
	\email{lichao@nxu.edu.cn, lichao166298@163.com}

	\subjclass[2020]{35J60, 52A20 }

\keywords{anisotropic $p$-Laplacian, anisotropic $p$-torsional rigidity, Brunn-Minkowski inequality}

\begin{document}
\begin{abstract}
In this paper, we prove a Brunn-Minkowski type inequality for the anisotropic $p$-torsional rigidity and characterize the equality cases.
\end{abstract}

\maketitle

\vskip 20pt

\section{Introduction and main results} 
 The Brunn-Minkowski inequality constitutes a foundational result in convex geometry, it implies the isoperimetric inequality and serves as a theoretical cornerstone for the theory of mixed volumes. Let $\mathcal K^n$ denote the class of compact convex subsets of $\mathbb R^n$ with nonempty interior and $V_n(K)$ denote the $n$-dimensional volume of $K$. The classical Brunn-Minkowski states that, for $K_0, K_1\in\mathcal K^n$ and $t\in[0,1]$, then
\begin{align*}
V_n((1-t)K_0+tK_1)^\frac{1}{n}\ge(1-t)V_n(K_0)^\frac{1}{n}+tV_n(K_1)^\frac{1}{n},
\end{align*}
with equality for $t\in(0,1)$ if and only if $K_0$ and $K_1$ are homothetic. Here, $(1-t)K_0+tK_1$ denotes the Minkowski combination of $K_0$ and $K_1$.

With the advancement of research on the Brunn-Minkowski inequality, its extension to functionals arising from elliptic boundary value problems has emerged as a central topic in modern geometric analysis, forging a rigorous and fruitful interface between convex geometry and nonlinear analysis. For instance,  the Brunn-Minkowski inequality of capacity \cite{AGHL2022,Borell1983,CJL1996,CS2003}, the first eigenvalue of the Finsler Laplacian \cite{WX2011}, anisotropic capacity \cite{BCS2018}, Hessian equations \cite{SP2012,LMX2010} and the principal eigenvalues of fully nonlinear homogeneous elliptic operators \cite{CFra2020}. More recently, Colesanti, Qin and Salani \cite{CQS2026} proved the Brunn-Minkowski inequality of the first eigenvalue of the Gaussian version of the $p$-Laplacian.
 
In this paper, we focus on the Brunn-Minkowski inequality for the anisotropic $p$-torsional rigidity, let $n\geq 2$, $1<p<\infty$ and let $F:\mathbb{R}^n\to[0,+\infty)$ be convex, even, positively homogeneous of degree one, belong to $C(\mathbb{R}^n)\cap C^\infty(\mathbb{R}^n\setminus\{0\})$. Assume that $F(\xi)>0$ for every $\xi\neq 0$ and that its unit ball $\mathcal W_F=\{\xi\in\mathbb{R}^n: F(\xi)\leq 1\}$ is strongly convex, in the sense that the principal curvatures of $\partial\mathcal W_F$ are positive and bounded away from zero. We write $A\Subset B$ to denote that $\overline{A}$ is a compact subset of $B$. By positivity, continuity and positive homogeneity, there exist constants $0<a\leq b<\infty$ such that
\begin{align}\label{Eq:Fyjd}
a|\xi|\leq F(\xi)\leq b|\xi|, \qquad \xi\in\mathbb{R}^n.
\end{align}
Moreover, Euler's identity gives
\begin{align}\label{eq:oiec}
\langle DF(\xi),\xi\rangle=F(\xi), \qquad \xi\neq 0.
\end{align}
Under these assumptions, $F^p$ is strictly convex and belongs to $C^1(\mathbb{R}^n)\cap C^\infty(\mathbb{R}^n\setminus\{0\})$, with $D(F^p)(0)=0$. Furthermore, it yield there exist constants $0<\lambda\leq\Lambda<\infty$, depending on $F$ and $p$, such that
\begin{align}\label{Eq:qscx}
\lambda|\xi|^{p-2}|\eta|^2\leq\left\langle D^2(F^p)(\xi)\eta,\eta\right\rangle\leq\Lambda|\xi|^{p-2}|\eta|^2,\qquad\xi\neq 0,\quad \eta\in\mathbb{R}^n.
\end{align}
The anisotropic $p$-Laplacian is defined for
$u\in W^{1,p}(\Omega)$ by
\begin{align}\label{eqgxs}
\Delta_p^F u=\operatorname{div}\left(\frac{1}{p}D(F^p)(\nabla u)\right).
\end{align}
where the divergence is taken in the sense of distributions.
Since $F^p\in C^1(\mathbb R^n)$ and $D(F^p)(0)=0$, this expression is defined also where $\nabla u=0$. For $\xi\ne0$, $\frac{1}{p}D(F^p)(\xi)=F^{p-1}(\xi)\nabla_{\xi} F(\xi)$. In case $F(\xi) = (\sum_k \xi_k^2)^{1/2}$ in \eqref{eqgxs}, the operator reduces to the usual $p$-Laplacian, for $p=2$, it is the Finsler Laplacian. 

Let $n\geq 2$, $1<p<\infty$ and let $F:\mathbb{R}^n\to[0,+\infty)$ be convex, even, positively homogeneous of degree one. For a nonempty bounded open set $\Omega\subset\mathbb R^n$, consider the torsion problem of anisotropic $p$-Laplacian, 
\begin{align}\label{Eq:patr}
\begin{cases}
-\Delta_p^F u=1 & \text{in }\Omega,\\ u=0 & \text{on }\partial\Omega.
\end{cases}
\end{align}
A function $u\in W_0^{1,p}(\Omega)$  is called a weak solution of \eqref{Eq:patr}, if
\begin{align}\label{eq:sofrfp}
\int_\Omega \left\langle F^{p-1}(\nabla u) \nabla_{\xi} F(\nabla u),\nabla\phi\right\rangle dx=\int_\Omega\phi dx
\end{align}
for every $\phi\in W_0^{1,p}(\Omega)$.  Under the assumptions above, \eqref{Eq:patr} has a unique weak solution, whose continuous representative is strictly positive in $\Omega$, see \cite[Subsection 2.4]{PDG2014}. The anisotropic $p$-torsional rigidity $\tau_{F,p}(\Omega) >0$ of $\Omega$ is defined by (see \cite{PDG2014,DGG2018})
\begin{align}\label{Eq:FPTR}
\tau_{F,p}(\Omega)=\int_\Omega F^p(\nabla u) dx=\int_\Omega u dx,
\end{align}
where $u$ is the unique weak solution of \eqref{Eq:patr}.  It also has the variational characterization  (see \cite{PDG2014,DGG2018})
\begin{align*}
\frac1{\tau_{F,p}(\Omega)^{p-1}}=\inf\left\{\frac{\int_\Omega F^p(\nabla w) dx}{[\int_\Omega|w| dx]^p}:\ w\in W_0^{1,p}(\Omega),\int_\Omega|w| dx>0\right\}.
\end{align*}

 For $K\in\mathcal K^n$,  $\tau_{F,p}(K)=\tau_{F,p}(\operatorname{int}K)$. The functional is translation invariant and positively homogeneous of degree $n+p/(p-1)$, i.e., for $\lambda>0$,   (see \cite{DGG2018,LCHAO2025})
\begin{align}\label{eq:qcx}
\tau_{F,p}(\lambda K)=\lambda^{n+p/(p-1)}\tau_{F,p}(K).
\end{align}
Moreover, $\tau_{F,p}(K+x)=\tau_{F,p}(K)$ for $K\in\mathcal K^n$ and $x\in\mathbb{R}^n$.

The aim of this paper is to prove a Brunn-Minkowski inequality for anisotropic $p$-torsional rigidity and to characterize its equality case. Our main result is the following.

\begin{theorem}\label{thm:main}
Let $n\geq 2$, $1<p<\infty$ and let $F:\mathbb{R}^n\to[0,+\infty)$ be convex, even, positively homogeneous of degree one, belong to $C(\mathbb{R}^n)\cap C^\infty(\mathbb{R}^n\setminus\{0\})$.  Let $K_0,K_1\in\mathcal K^n$, fix $t\in(0,1)$ and let $K_t=(1-t)K_0+tK_1$.  Let $u_i$ be the unique weak solution of  \eqref{Eq:patr} in $K_i$, for $i=0,1,t$. Then
$$
\tau_{F,p}(K_t)^{\frac{p-1}{n(p-1)+p}}\geq(1-t)\tau_{F,p}(K_0)^{\frac{p-1}{n(p-1)+p}}+t\tau_{F,p}(K_1)^{\frac{p-1}{n(p-1)+p}},
$$
with equality for $t\in(0,1)$ if and only if $K_0$ and $K_1$ are homothetic.
\end{theorem}

Let $p=2$ in \eqref{eqgxs}, the anisotropic $p$-Laplacian reduces to the Finsler Laplacian. Taking $p=2$ in Theorem \ref{thm:main}, $\tau_{F,2}$ becomes the anisotropic torsional rigidity and we thereby obtain the Brunn-Minkowski inequality for the anisotropic torsional rigidity as follows.
\begin{corollary}\label{cor:p2}
Let $n\geq 2$, $1<p<\infty$ and let $F:\mathbb{R}^n\to[0,+\infty)$ be convex, even, positively homogeneous of degree one, belong to $C(\mathbb{R}^n)\cap C^\infty(\mathbb{R}^n\setminus\{0\})$.  Let $K_0,K_1\in\mathcal K^n$, fix $t\in(0,1)$ and let $K_t=(1-t)K_0+tK_1$.  Then
$$\tau_{F,2}(K_t)^\frac{1}{n+2}\geq(1-t)\tau_{F,2}(K_0)^\frac{1}{n+2}+t\tau_{F,2}(K_1)^\frac{1}{n+2},$$
with equality for $t\in(0,1)$ if and only if $K_0$ and $K_1$ are homothetic.
\end{corollary}

If $F(\xi) = (\sum_k \xi_k^2)^{1/2}$ in Theorem \ref{thm:main}, we write $\tau_p$ for $\tau_{F,p}$. In particular, $\tau_2$ is the classical torsional rigidity. Borell \cite{Borell1985} proved that
\begin{align}\label{eq:jdtr}
\tau_2(K_t)^\frac{1}{n+2}\geq(1-t)\tau_2(K_0)^\frac{1}{n+2}+t\tau_2(K_1)^\frac{1}{n+2},
\end{align}
and Colesanti \cite{COA2005} showed that equality for $t\in(0,1)$ holds if and only if $K_0$ and $K_1$ are homothetic. Colesanti, Cuoghi and Salani \cite{CCS2006} extended \eqref{eq:jdtr} to the $p$-Laplace operator. With the integral normalization used here, their result reads
\begin{align}\label{eq:lptr}
\tau_p(K_t)^{\frac{p-1}{n(p-1)+p}}\geq(1-t)\tau_p(K_0)^{\frac{p-1}{n(p-1)+p}}+t\tau_p(K_1)^{\frac{p-1}{n(p-1)+p}},
\end{align}
again with equality for $t\in(0,1)$ precisely for homothetic bodies. The functional denoted by $\tau$ in \cite{CCS2006} is $\tau_p^{p-1}$, so \eqref{eq:lptr} is equivalent to their formulation. Related Brunn-Minkowski inequalities and Minkowski problems for
torsional rigidity are studied in \cite{CD2020,CF2024,HuJ2025,HuZh2023,LiZhu2020,ZXZP20261,ZXZP2026}. 
Estimates for anisotropic torsional rigidity and associated functionals can also be found in \cite{BGM2018,PDG2014,DGG2018}.

The paper is organized as follows. Section \ref{sec2} contains the notation, preliminary results and the regularization argument. Section   \ref{sec3} gives the proof of Theorem \ref{thm:main}, including the equality case.

\section{Preliminaries}\label{sec2}
In this section, we present some results needed in the proof of the main theorem.  By setting $f=p$ and $H=F^p$ in Theorem 1.1, Proposition 2.1 and Proposition 4.5 of \cite{MRSS2024} (see also Appendix A of \cite{MRSS2024} for the equivalence between the strong convexity of $\{F \leq 1\}$ and condition \eqref{Eq:qscx}), we can obtain the following lemmas.

\begin{lemma}\label{lemaxl}
Let $\Omega \subseteq \mathbb{R}^n$ be bounded and convex, $1 < p < \infty$, $n \geq 2$. Let $F:\mathbb{R}^n \to [0,+\infty)$ be a convex, positively $1$-homogeneous function vanishing only at the origin and let $F^p$ be strongly convex in the sense of \eqref{Eq:qscx}. Let $u \in W_0^{1,p}(\Omega)$ be a non-negative, non-trivial energy minimizer, i.e., $u$ is a non-negative weak solution of problem \eqref{Eq:patr}. Then $u^{(p-1)/p}$ is concave in $\Omega$.
\end{lemma}

\begin{remark}
Let $p=2$ in Lemma \ref{lemaxl}. If $u$ is a solution of problem \eqref{Eq:patr} with $p=2$, then $u^{1/2}$ is concave, this was obtained by Bianchini and Salani \cite[Page 47]{BMP2013}.
\end{remark}

\begin{lemma}[Anisotropic Hopf Lemma]\label{lemhpf}
Let $\Omega\subseteq\mathbb{R}^n$ be a bounded connected open set with $\partial\Omega\in C^2$.  Let $F\in C(\mathbb{R}^n)\cap C^\infty(\mathbb{R}^n\setminus\{0\})$ be convex and positively $1$-homogeneous and assume $F^p\in C^1(\mathbb{R}^n)\cap C^\infty(\mathbb{R}^n\setminus\{0\})$ satisfies \eqref{Eq:qscx}. If $u\in W_0^{1,p}(\Omega)$ is a non-negative non-trivial weak solution of \eqref{Eq:patr}, then for some $\alpha\in(0,1)$, $u\in C^{1,\alpha}(\overline\Omega)$, $u>0$ in $\Omega$ and
\begin{align*}
\frac{\partial u}{\partial n}<0 \quad\text{on }\partial\Omega,
\end{align*}
where $n$ is the outward unit normal to $\partial\Omega$.
\end{lemma}

The following is a version of the concavity maximum principle for three functions that is needed.

\begin{lemma}\label{lemsfa}
Let $\Omega_0,\Omega_1\subset\mathbb{R}^n$ be nonempty bounded convex open sets, fix $t\in(0,1)$ and let $\Omega_t=(1-t)\Omega_0+t\Omega_1$. Let $G$ be a convex open set containing these three regions and let $I\subset\mathbb{R}$ be an interval. For $i=0,1,t$, let $u_i\in C^2(\Omega_i)\cap C(\overline{\Omega_i})$, $u_i(\Omega_i)\subset I$ and suppose they satisfy the equation
\begin{equation*}
-\operatorname{tr}\big(A(Du_i)D^2u_i\big)=b(x,u_i,Du_i).
\end{equation*}
Assume:
\begin{enumerate}
\item $A\in C^1(\mathbb{R}^n,\mathbb{R}^{n\times n})$ is a symmetric matrix satisfying
\begin{equation*}
\lambda|\eta|^2\leq \langle A(\xi)\eta,\eta\rangle\leq\Lambda|\eta|^2,
\end{equation*}
for all $\xi,\eta\in\mathbb{R}^n$, where $0<\lambda\leq\Lambda$.
\item $b:G\times I\times\mathbb{R}^n\to(0,\infty)$ is continuous, differentiable with respect to $x,\xi$ and
\begin{equation*}
\partial_xb,\ \partial_\xi b\in L^\infty_{\mathrm{loc}}.
\end{equation*}
\item For fixed $(x,\xi)$, the function $s\longmapsto b(x,s,\xi)$ is strictly decreasing on $I$.
\item For fixed $\xi$, $b(\cdot,\cdot,\xi)$ is jointly harmonic concave with respect to $(x,s)$, i.e., $(x,s)\longmapsto\frac1{b(x,s,\xi)}$ is convex on $G\times I$.
\end{enumerate}
Define
\begin{equation*}
c_t(x,y)=u_t\big((1-t)x+ty\big)-(1-t)u_0(x)-t u_1(y),
\end{equation*}
and
\begin{equation*}
\bar c_t=\min_{\overline{\Omega_0}\times\overline{\Omega_1}}c_t.
\end{equation*}
If $\bar c_t<0$, then $\bar c_t$ cannot be attained in $\Omega_0\times\Omega_1$.
\end{lemma}

\begin{proof}
Since $u_i\in C(\overline{\Omega_i})$ and $(1-t)\overline{\Omega_0}+t\overline{\Omega_1}\subset\overline{\Omega_t}$, the function $c_t$ is continuous on the compact set $\overline{\Omega_0}\times\overline{\Omega_1}$. Thus, its minimum $\bar c_t$ exists.

Assume for contradiction that there exists an interior point $(x_0,y_0)\in\Omega_0\times\Omega_1$ such that $c_t(x_0,y_0)=\bar c_t<0$. Let $z_0=(1-t)x_0+ty_0\in\Omega_t$. Since $t\in(0,1)$ and $(x_0,y_0)$ is an interior local minimum point, we have $D_xc_t(x_0,y_0)=0$ and $D_yc_t(x_0,y_0)=0$. We can deduce that
\begin{align}\label{eql1w}
Du_0(x_0)=Du_1(y_0)=Du_t(z_0)=:\xi.
\end{align}
Here, $\xi$ denotes the common gradient of the three functions at the respective points. Consequently, the coefficient matrices in the three equations at these points reduce to the same matrix, namely $A(\xi)$. For convenience, let
\begin{align}\label{eql2w}
b_0=b(x_0,u_0(x_0),\xi), \quad b_1=b(y_0,u_1(y_0),\xi), \quad b_t=b(z_0,u_t(z_0),\xi).
\end{align}
By assumption, $b_0,b_1,b_t>0$. Combining this with \eqref{eql1w} and \eqref{eql2w}, we have
\begin{align}\label{eql3w}
-\operatorname{tr}\!\big(A(\xi)D^2u_0(x_0)\big)=b_0, \quad -\operatorname{tr}\!\big(A(\xi)D^2u_1(y_0)\big)=b_1, \quad -\operatorname{tr}\!\big(A(\xi)D^2u_t(z_0)\big)=b_t.
\end{align}

Let $\mu_0, \mu_1 \in \mathbb{R}$ and $\eta \in \mathbb{R}^n$ and consider the function $g(r) = c_t(x_0 + r\mu_0\eta, y_0 + r\mu_1\eta)$. For sufficiently small $|r|$, we have $x_0 + r\mu_0\eta\in\Omega_0$ and $y_0 + r\mu_1\eta\in\Omega_1$. Since $g(r)$ has a local minimum at $r=0$, we have $g''(0) \geq 0$. Since $\eta$ is arbitrary, the following matrix inequality is obtained
\begin{equation*}
Q=\big((1-t)\mu_0 + t\mu_1\big)^2 D^2 u_t(z_0) - (1-t)\mu_0^2 D^2 u_0(x_0) - t\mu_1^2 D^2 u_1(y_0) \geq 0.
\end{equation*}
Since $A(\xi)$ is symmetric positive definite and $Q$ is positive semi-definite, we have $\operatorname{tr}(A(\xi)Q)\geq 0$. Substituting \eqref{eql3w} gives
\begin{equation*}
\bigl((1-t)\mu_0+t\mu_1\bigr)^2b_t \leq(1-t)\mu_0^2b_0+t\mu_1^2b_1.
\end{equation*}
Choosing $\mu_0 = \frac{1/b_0}{(1-t)/b_0+t/b_1}$ and $\mu_1 = \frac{1/b_1}{(1-t)/b_0+t/b_1}$ yields
\begin{align}\label{eql4w}
b_t \leq \left(\frac{1-t}{b_0}+\frac{t}{b_1}\right)^{-1}.
\end{align}
From $c_t(x_0,y_0)<0$, we have $u_t(z_0)<(1-t)u_0(x_0)+tu_1(y_0)$. Since $b$ is strictly decreasing with respect to its second variable, we get
\begin{align}\label{eql5w}
b_t > b\big(z_0, (1-t)u_0(x_0)+tu_1(y_0), \xi\big).
\end{align}
By the harmonic concavity of $b$ (i.e., the convexity of $1/b$), we have
\begin{align}\label{eql6w}
b\big(z_0, (1-t)u_0(x_0)+tu_1(y_0), \xi\big) \geq \left(\frac{1-t}{b_0}+\frac{t}{b_1}\right)^{-1}.
\end{align}
From \eqref{eql5w} and \eqref{eql6w}, we obtain $b_t > \left(\frac{1-t}{b_0}+\frac{t}{b_1}\right)^{-1}$, which contradicts \eqref{eql4w}. Hence the assumption is false and the proof is complete.
\end{proof}

To apply Lemma \ref{lemsfa}, we first construct $C^2$ approximations of the transformed torsion functions on interior subdomains.

\begin{lemma}\label{lemhsy}
Let $n\geq 2$, $1<p<\infty$ and let $F:\mathbb{R}^n\to[0,+\infty)$ be convex, even, positively homogeneous of degree one, belong to $C(\mathbb{R}^n)\cap C^\infty(\mathbb{R}^n\setminus\{0\})$. Let $\Omega_0,\Omega_1\subset\mathbb{R}^n$ be nonempty bounded convex open sets, fix $t\in(0,1)$ and let $\Omega_t=(1-t)\Omega_0+t\Omega_1$. Let $u_i$ be the unique weak solution of  \eqref{Eq:patr} in $\Omega_i$, for $i=0,1,t$. Set
\begin{equation*}
v_i=u_i^{(p-1)/p}, \qquad \Omega_{i,\delta}=\{x\in\Omega_i:\operatorname{dist}(x,\partial\Omega_i)>\delta\}, \qquad K_{i,\delta}=\overline{\Omega_{i,\delta}}.
\end{equation*}
For every sufficiently small fixed $\delta>0$, there exist a constant $\epsilon_\delta>0$ and
positive functions $u_{i,\epsilon}\in W^{1,p}(\Omega_{i,\delta/2})$, defined for $0<\epsilon<\epsilon_\delta$, such that, with $v_{i,\epsilon}=u_{i,\epsilon}^{(p-1)/p}$, we have
\begin{equation*}
v_{i,\epsilon}\in C^2(\Omega_{i,\delta})\cap C(K_{i,\delta}),
\end{equation*}
and
\begin{equation*}
u_{i,\epsilon}\longrightarrow u_i, \qquad v_{i,\epsilon}\longrightarrow v_i \quad\text{uniformly on }K_{i,\delta} \quad\text{as }\epsilon\to0^+.
\end{equation*}
Moreover, for every sufficiently small fixed $\epsilon>0$, the three functions $v_{i,\epsilon}$ satisfy
\begin{equation*}
-\operatorname{tr}\left(A(Dv_{i,\epsilon})D^2v_{i,\epsilon}\right)=b(v_{i,\epsilon},Dv_{i,\epsilon}) \quad\text{in }\Omega_{i,\delta},
\end{equation*}
with the same coefficients $A$ and $b$ satisfying the assumptions of Lemma \ref{lemsfa}, with $G=\mathbb{R}^n$ and $I=(0,\infty)$. The coefficients and their ellipticity constants may depend on $\delta$ and $\epsilon$.
\end{lemma}

\begin{proof}
Let $\rho\in C_c^\infty(B_1)$ be non-negative, even and normalized so that $\int_{\mathbb{R}^n}\rho dx=1$. Define $\rho_\epsilon(\eta)=\epsilon^{-n}\rho(\eta/\epsilon)$ and
\begin{align}\label{eql7w}
H_\epsilon(\xi)=(F^p*\rho_\epsilon)(\xi)+\epsilon(\epsilon^2+|\xi|^2)^{p/2},\qquad 0<\epsilon<1.
\end{align}
The function $H_\epsilon$ is smooth and even on all of $\mathbb{R}^n$, so $DH_\epsilon(0)=0$. Since $\int_{\mathbb{R}^n} \rho_\epsilon(\eta) d\eta=1$ and $\int_{\mathbb{R}^n}\eta\rho_\epsilon(\eta) d\eta=0$, the Jensen's inequality gives $H_\epsilon\geq F^p$. Moreover,
$$
H_\epsilon\longrightarrow F^p\quad\text{locally uniformly on }\mathbb{R}^n,
$$
and homogeneity of $F$ gives the bounds
\begin{align}\label{eql8w}
0\leq H_\epsilon(\xi)\leq C(|\xi|^p+\epsilon^p),\qquad |DH_\epsilon(\xi)|\leq C(\epsilon+|\xi|)^{p-1}.
\end{align}
In particular,
\begin{align}\label{eql9w}
H_\epsilon(0)=\epsilon^p\int_{\mathbb{R}^n}\rho(\eta)F^p(\eta) d\eta+\epsilon^{p+1}\longrightarrow0.
\end{align}

The convolution $F^p*\rho_\epsilon$ in \eqref{eql7w} is convex. Direct computation of the Hessian of the second term yields
$$
\left\langle D^2\!\left[\epsilon(\epsilon^2+|\xi|^2)^{p/2}\right]\eta,\eta\right\rangle\geq p\min\{1,p-1\}\epsilon(\epsilon^2+|\xi|^2)^{(p-2)/2}|\eta|^2.
$$
For the upper bound, by the change of variables, we have
$$
D^2(F^p*\rho_\epsilon)(\xi)=\epsilon^{p-2}D^2(F^p*\rho)(\xi/\epsilon)
$$
gives a bound $C\epsilon^{p-2}$ when $|\xi|\leq2\epsilon$. When $|\xi|>2\epsilon$, the convolution avoids the origin and smoothness and homogeneity give a bound $C|\xi|^{p-2}$. Together with the explicit second term, these facts imply that, for every fixed $\epsilon>0$, there are $0<c_\epsilon\leq C_\epsilon<\infty$ such that
\begin{align}\label{eql10w}
c_\epsilon(\epsilon+|\xi|)^{p-2}|\eta|^2\leq\langle D^2H_\epsilon(\xi)\eta,\eta\rangle\leq C_\epsilon(\epsilon+|\xi|)^{p-2}|\eta|^2
\end{align}
for every $\xi,\eta\in\mathbb{R}^n$. In particular, the Hessian is positive definite everywhere, including at the origin.

Fix $\delta>0$ sufficiently small that all three $\Omega_{i,\delta}$ are nonempty. The inner domains are bounded convex open sets and $K_{i,\delta/2}\Subset\Omega_i$, $K_{i,3\delta/4}\Subset\Omega_{i,\delta/2}$, $K_{i,\delta}\Subset\Omega_{i,3\delta/4}$.
Since $u_i$ is positive and continuous (see \cite{PDG2014,BCG2018}), fix $i$ and set $m=\frac12\min_{K_{i,\delta/2}}u_i$, $M=2\max_{K_{i,\delta/2}}u_i$.
Then $0<m<M<\infty$ and $2m\leq u_i\leq M/2$ on $K_{i,\delta/2}$. For $s>0$, define
$$
f_\epsilon(s,z)=\frac{1}{p}\left(\frac{p}{p-1}\right)^{p}sH_\epsilon\!\left(\frac{p-1}{p}s^{-1/p}z\right)-s,
$$
and consider
\begin{align}\label{eql11w}
J_{i,\epsilon}(w)=\int_{\Omega_{i,\delta/2}}f_\epsilon(w,Dw) dx,
\end{align}
on the nonempty class
$$
\mathcal A_{i,\delta}=\{w\in W^{1,p}(\Omega_{i,\delta/2}):w-u_i\in W_0^{1,p}(\Omega_{i,\delta/2}),\ m\leq w\leq M\text{ a.e.}\}.
$$
By $p$-homogeneity of $F^p$ and $H_\epsilon\geq F^p$,
$$
\frac1pF^p(z)-s\leq f_\epsilon(s,z).
$$
Using \eqref{eql8w}, we obtain constants $c,C>0$, independent of $\epsilon$, such that
\begin{align}\label{eql12w}
c(1+|z|^p)\leq f_\epsilon(s,z)+M+1\leq C(1+|z|^p),\qquad m\leq s\leq M.
\end{align}
The admissible class is convex and norm closed, hence weakly closed. Since $\Omega_{i,\delta/2}$ is a bounded convex domain, it is Lipschitz and $W^{1,p}(\Omega_{i,\delta/2})\hookrightarrow L^p(\Omega_{i,\delta/2})$ is compact. The bounds above give coercivity and continuity of $f_\epsilon$ and its convexity in $z$ give sequential weak lower semicontinuity on the admissible class. The direct method therefore provides a minimizer $u_{i,\epsilon}\in\mathcal A_{i,\delta}$.

To identify its limit, set
$$
J_i(w)=\int_{\Omega_{i,\delta/2}}\left[\frac1pF^p(Dw)-w\right]dx.
$$
The restriction of $u_i$ is the unique minimizer of $J_i$ on $u_i+W_0^{1,p}(\Omega_{i,\delta/2})$. Indeed, convexity and the weak equation give, for every $w$ in this affine space,
$$
\begin{aligned}
J_i(w)-J_i(u_i)&\geq\int_{\Omega_{i,\delta/2}}\left[\frac1pD(F^p)(Du_i)\cdot D(w-u_i)-(w-u_i)\right]dx=0.
\end{aligned}
$$
The weak equation can be tested with $w-u_i$ by zero extension to $\Omega_i$ and density. Strict convexity of $F^p$, which follows from the assumptions on $F$, gives uniqueness with the prescribed boundary values.

Minimality and $H_\epsilon\geq F^p$ imply
$$
J_i(u_i)\leq J_i(u_{i,\epsilon})\leq J_{i,\epsilon}(u_{i,\epsilon})\leq J_{i,\epsilon}(u_i).
$$
Dominated convergence, using \eqref{eql12w}, gives $J_{i,\epsilon}(u_i)\to J_i(u_i)$. The same inequalities give a uniform $W^{1,p}(\Omega_{i,\delta/2})$ bound. Every weak accumulation point lies in $\mathcal A_{i,\delta}$ and minimizes $J_i$ and hence equals $u_i$. Compactness of the embedding into $L^p(\Omega_{i,\delta/2})$ therefore yields
\begin{align}\label{eql13w}
u_{i,\epsilon}\rightharpoonup u_i\text{ in }W^{1,p}(\Omega_{i,\delta/2}),\qquad u_{i,\epsilon}\longrightarrow u_i\text{ in }L^p(\Omega_{i,\delta/2})
\end{align}
for the entire family. Strong convergence of the gradients is not needed below.

We next obtain local H\"{o}lder estimates independent of $\epsilon$. Let $\phi\in W^{1,p}(\Omega_{i,\delta/2})$ have compact support $\operatorname{supp}\phi\Subset\Omega_{i,\delta/2}$ and put
$$
\widetilde w=\max\{m,\min\{u_{i,\epsilon}+\phi,M\}\}.
$$
This function is admissible, agrees with $u_{i,\epsilon}$ outside $\operatorname{supp}\phi$ and satisfies $|D\widetilde w|\leq|D(u_{i,\epsilon}+\phi)|$ a.e. Localized minimality and \eqref{eql12w} give
$$
\begin{aligned}
c\int_{\operatorname{supp}\phi}(1+|Du_{i,\epsilon}|^p) dx&\leq\int_{\operatorname{supp}\phi}[f_\epsilon(u_{i,\epsilon},Du_{i,\epsilon})+M+1] dx\\
&\leq\int_{\operatorname{supp}\phi}[f_\epsilon(\widetilde w,D\widetilde w)+M+1] dx\\
&\leq C\int_{\operatorname{supp}\phi}(1+|D(u_{i,\epsilon}+\phi)|^p) dx.
\end{aligned}
$$
Thus $u_{i,\epsilon}$ is a local quasiminimizer of $\int_{\operatorname{supp}\phi}(1+|Dw|^p) dx$ with a constant independent of $\epsilon$. The scalar quasiminimizer estimate \cite[Theorem 4.2]{GG1984}, together with the uniform $W^{1,p}$ and $L^\infty$ bounds, gives uniform local H\"{o}lder estimates. By Arzel\`{a}-Ascoli and \eqref{eql13w},
\begin{align}\label{eql14w}
u_{i,\epsilon}\longrightarrow u_i\quad\text{locally uniformly in }\Omega_{i,\delta/2}.
\end{align}
Indeed, every subsequential local uniform limit is identified with $u_i$ by the $L^p$ convergence.

Since $2m\leq u_i\leq M/2$, there is a threshold $\epsilon_{i,\delta}>0$ such that
$$
\frac{3m}{2}\leq u_{i,\epsilon}\leq\frac{3M}{4}\quad\text{on }\overline{\Omega_{i,3\delta/4}},\qquad 0<\epsilon<\epsilon_{i,\delta}.
$$
Here and below we use the continuous representatives supplied by the quasiminimizer estimate. Thus both constraints are inactive on a neighborhood of every compact subset of $\Omega_{i,3\delta/4}$.

For $\xi=\frac{p-1}{p}s^{-1/p}z$, direct differentiation gives
$$
D_zf_\epsilon(s,z)=\frac1p\left(\frac{p}{p-1}\right)^{p-1}s^{1-1/p}DH_\epsilon(\xi),\qquad \partial_sf_\epsilon(s,z)=\frac1p\left(\frac{p}{p-1}\right)^{p}\left[H_\epsilon(\xi)-\frac1p\xi\cdot DH_\epsilon(\xi)\right]-1.
$$
On $m\leq s\leq M$, these derivatives satisfy
$$
|D_zf_\epsilon(s,z)|\leq C_\epsilon(1+|z|^{p-1}),\qquad |\partial_sf_\epsilon(s,z)|\leq C_\epsilon(1+|z|^p).
$$
Consequently, for every bounded $W^{1,p}$ function $\phi$ compactly supported in $\Omega_{i,3\delta/4}$, the variations $u_{i,\epsilon}+h\phi$ are admissible for small $|h|$ and differentiation under the integral is justified by an integrable bound of the form $C_\phi(1+|Du_{i,\epsilon}|^p+|D\phi|^p)$. We obtain
\begin{align}\label{eql15w}
\int_{\Omega_{i,3\delta/4}}\left[D_zf_\epsilon(u_{i,\epsilon},Du_{i,\epsilon})\cdot D\phi+\partial_sf_\epsilon(u_{i,\epsilon},Du_{i,\epsilon})\phi\right]dx=0.
\end{align}

Set $v=v_{i,\epsilon}=u_{i,\epsilon}^{(p-1)/p}$ for the moment. The Sobolev chain rule and the positive bounds give
$$
v\in W^{1,p}(\Omega_{i,\delta/2}),\qquad Dv=\frac{p-1}{p}u_{i,\epsilon}^{-1/p}Du_{i,\epsilon},\qquad m^{(p-1)/p}\leq v\leq M^{(p-1)/p}.
$$
For $\psi\in C_c^\infty(\Omega_{i,3\delta/4})$, the function $\phi=\psi/v$ is an allowed bounded Sobolev variation in \eqref{eql15w}. Substituting
$$
D(\psi/v)=\frac{D\psi}{v}-\frac{\psi}{v^2}Dv,\qquad D_zf_\epsilon(u_{i,\epsilon},Du_{i,\epsilon})=\frac1p\left(\frac{p}{p-1}\right)^{p-1}v DH_\epsilon(Dv),
$$
and collecting terms gives
\begin{align}\label{eql16w}
\int_{\Omega_{i,3\delta/4}}DH_\epsilon(Dv)\cdot D\psi dx=\int_{\Omega_{i,3\delta/4}}b_\epsilon(v,Dv)\psi dx,
\end{align}
where
\begin{align}\label{eql17w}
b_\epsilon(s,\xi)=\frac{p}{(p-1)s}\left[\xi\cdot DH_\epsilon(\xi)-H_\epsilon(\xi)+p\left(\frac{p-1}{p}\right)^p\right],\qquad s>0.
\end{align}
This establishes the transformed equation in the weak sense without using second derivatives of $v$.

We now fix $\epsilon>0$ below the threshold above and set $a(\xi)=DH_\epsilon(\xi)$. This flux is smooth, independent of $x$ and $s$ and
satisfies $a(0)=0$. Its derivative satisfies \eqref{eql10w}. On every compact interval $J\Subset(0,\infty)$,
$$
|b_\epsilon(s,\xi)|\leq C_{\epsilon,J}(1+|\xi|)^p,\qquad s\in J.
$$
Choose $J$ whose interior contains $[m^{(p-1)/p},M^{(p-1)/p}]$. Extend $b_\epsilon$ continuously to all real $s$ by keeping its value constant beyond the endpoints of $J$. The extension agrees with the original coefficient on the range of $v$ and satisfies the same natural growth bound for all $s$. The hypotheses of the interior gradient regularity theorem for bounded scalar weak solutions \cite[Theorem 1]{Tolksdorf1984} are therefore satisfied, with ellipticity weight $(\epsilon+|\xi|)^{p-2}$. It follows that $v\in C^{1,\alpha}_{\mathrm{loc}}(\Omega_{i,3\delta/4})$ for a positive local exponent. Neither this exponent nor the estimates are required to be uniform in $\epsilon$.

For completeness, we justify the next regularity step. Choose $V\Subset U\Subset\Omega_{i,3\delta/4}$ and a neighborhood $U'\Subset\Omega_{i,3\delta/4}$ of $\overline U$. The preceding result bounds $Dv$ on $U'$. Hence $D^2H_\epsilon$ has a fixed positive lower bound and a finite upper bound on a ball containing the gradient values in $U'$. All derivatives of $b_\epsilon$ needed below are bounded on the attained compact range of $(v,Dv)$.

For a coordinate vector $e_k$ and sufficiently small $h$, write $w_h(x)=[v(x+he_k)-v(x)]/h$. Taking difference quotients in \eqref{eql16w} yields a weak equation whose principal matrix is
$$
\mathcal A_h(x)=\int_0^1D^2H_\epsilon\bigl((1-r)Dv(x)+rDv(x+he_k)\bigr) dr.
$$
It is bounded and uniformly positive definite independently of $h$. By the mean value formula,
$$
\frac{b_\epsilon(v(x+he_k),Dv(x+he_k))-b_\epsilon(v(x),Dv(x))}{h}=a_h(x)w_h+\gamma_h(x)\cdot Dw_h,
$$
where $a_h,\gamma_h$ are bounded independently of $h$. Testing with $\zeta^2w_h$, for $\zeta\in C_c^\infty(U)$ equal to $1$ on $V$ and using Young's inequality gives
$$
\int_V|Dw_h|^2 dx\leq C_{\epsilon,U,V}\int_U|w_h|^2 dx.
$$
Since $v$ is locally Lipschitz, the right-hand side is bounded independently of $h$. The difference quotient criterion therefore gives $v\in W^{2,2}_{\mathrm{loc}}(\Omega_{i,3\delta/4})$.

Now let $w=\partial_kv$. Distributional differentiation of \eqref{eql16w} is justified and gives
$$
\int_{\Omega_{i,3\delta/4}}D^2H_\epsilon(Dv)Dw\cdot D\psi dx=-\int_{\Omega_{i,3\delta/4}}b_\epsilon(v,Dv)\partial_k\psi dx,\qquad \psi\in C_c^\infty(\Omega_{i,3\delta/4}).
$$
Equivalently,
$$
\operatorname{div}\!\left(D^2H_\epsilon(Dv)Dw\right)=\operatorname{div}\!\left(-e_kb_\epsilon(v,Dv)\right).
$$
On each interior compact set, the principal matrix is uniformly elliptic and belongs to $C^\beta$ and the vector field on the right belongs to $C^\beta$, for some $\beta\in(0,1)$. This follows from $v\in C^{1,\alpha}$, the smoothness of $H_\epsilon$ at every gradient value, including zero and the smoothness of the original $b_\epsilon$ on $(0,\infty)\times\mathbb{R}^n$. Interior Schauder regularity for linear divergence-form equations \cite[Corollary 8.36]{GT2001}, applied with empty boundary portion, gives $w\in C^{1,\beta}_{\mathrm{loc}}$. Thus $v\in C^{2,\beta}_{\mathrm{loc}}$ on interior neighborhoods, with constants and exponents allowed to depend on $\epsilon$ and the neighborhoods. In particular, $v$ is $C^2$ on a neighborhood of $K_{i,\delta}$ and
$$
-\operatorname{tr}\!\left(D^2H_\epsilon(Dv)D^2v\right)=b_\epsilon(v,Dv)\quad\text{classically in }\Omega_{i,3\delta/4}.
$$
The local uniform convergence \eqref{eql14w} gives uniform convergence of $u_{i,\epsilon}$ on $K_{i,\delta}$. Since $s\mapsto s^{(p-1)/p}$ is Lipschitz on $[m,M]$, it also gives uniform convergence of $v_{i,\epsilon}$ to $v_i$ there.

It remains to verify the common coefficient conditions. By convexity,
$$
\xi\cdot DH_\epsilon(\xi)-H_\epsilon(\xi)\geq-H_\epsilon(0).
$$
Choose a threshold $\epsilon_*>0$ such that $H_\epsilon(0)<\frac p2\left(\frac{p-1}{p}\right)^p$ for $0<\epsilon<\epsilon_*$, which is possible by \eqref{eql9w}. Then
$$
B_\epsilon(\xi):=\xi\cdot DH_\epsilon(\xi)-H_\epsilon(\xi)+p\left(\frac{p-1}{p}\right)^p\geq\frac p2\left(\frac{p-1}{p}\right)^p>0
$$
for every $\xi$. Hence, on $(0,\infty)\times\mathbb{R}^n$,
$$
b_\epsilon(s,\xi)=\frac{pB_\epsilon(\xi)}{(p-1)s}>0,\qquad \partial_sb_\epsilon(s,\xi)=-\frac{b_\epsilon(s,\xi)}s<0,\qquad D_\xi b_\epsilon(s,\xi)=\frac{p}{(p-1)s}D^2H_\epsilon(\xi)\xi.
$$
The coefficient is smooth and has all the required local derivative bounds. For fixed $\xi$ its reciprocal $\frac1{b_\epsilon(s,\xi)}=\frac{p-1}{p}\frac{s}{B_\epsilon(\xi)}$ is affine in $s$. With the convention $b_\epsilon(x,s,\xi)=b_\epsilon(s,\xi)$, it is independent of $x$ and its reciprocal is jointly convex in $(x,s)$.

Take $\epsilon_\delta=\min\{1,\epsilon_*,\epsilon_{0,\delta},\epsilon_{1,\delta},\epsilon_{t,\delta}\}$. For each fixed $0<\epsilon<\epsilon_\delta$, choose a common $R>1$ such that for $i=0,1,t$, $Dv_{i,\epsilon}(K_{i,\delta})\subset B_R$. This is possible by the regularity on neighborhoods of the three compact sets. Choose $\chi\in C_c^\infty(B_{2R})$ with $0\leq\chi\leq1$ and $\chi=1$ on $B_R$ and set
$$
A_{\delta,\epsilon}(\xi)=\chi(\xi)D^2H_\epsilon(\xi)+(1-\chi(\xi))\mathrm{Id}.
$$
This is a smooth symmetric matrix field. If
$$
\lambda_{\delta,\epsilon}=\min\left\{1,\min_{\overline{B_{2R}}}\lambda_{\min}(D^2H_\epsilon)\right\},\qquad \Lambda_{\delta,\epsilon}=\max\left\{1,\max_{\overline{B_{2R}}}\lambda_{\max}(D^2H_\epsilon)\right\},
$$
then $0<\lambda_{\delta,\epsilon}\leq\Lambda_{\delta,\epsilon}<\infty$ and
$$
\lambda_{\delta,\epsilon}|\eta|^2\leq\langle A_{\delta,\epsilon}(\xi)\eta,\eta\rangle\leq\Lambda_{\delta,\epsilon}|\eta|^2\quad\text{for all }\xi,\eta\in\mathbb{R}^n.
$$
On all three attained gradient ranges, $A_{\delta,\epsilon}=D^2H_\epsilon$. Thus the three classical equations have these same coefficients and all the coefficient conditions of Lemma \ref{lemsfa} hold.
\end{proof}

\begin{lemma}[Pr\'ekopa-Leindler inequality]\label{lemPLI}
Let $0 < t < 1$ and let $f, g, h$ be nonnegative, Lebesgue integrable real functions on $\mathbb{R}^n$ with
\begin{align}
h\big((1-t)x + ty\big) \geq f(x)^{1-t} g(y)^{t}\quad \text{for } x, y \in \mathbb{R}^n.
\end{align}
\textit{Then}
\begin{align}
\int_{\mathbb{R}^n} h(x) dx
\geq\left( \int_{\mathbb{R}^n} f(x) dx \right)^{1-t}
\left( \int_{\mathbb{R}^n} g(x) dx \right)^{t}.
\end{align}
Equality holds assuming $0 < \int_{\mathbb{R}^n} f dx,  \int_{\mathbb{R}^n} g dx < \infty$ if and only if for $a = \frac{\int_{\mathbb{R}^n} f dx}{\int_{\mathbb{R}^n} g dx}$, there exists a log-concave function $\psi$ and $w \in \mathbb{R}^n$ such that
\begin{itemize}
\item[(a1)] $h(x) = \psi(x)$ for a.e. $x$ and $h(x) \geq \psi(x)$ for $x \in \operatorname{int}\operatorname{supp} \psi$,
\item[(a2)] $f(x) = a^{t} \psi(x + tw)$  for a.e. $x$ and $f(x) \leq a^{t} \psi(x + tw)$ for $x \in \mathbb{R}^n$,
\item[(a3)] $g(x) = a^{-(1-t)} \psi\big(x - (1-t)w\big)$  for a.e. $x$ and $g(x) \leq a^{-(1-t)} \psi\big(x - (1-t)w\big)$ for each $x \in \mathbb{R}^n$.
\end{itemize}
\end{lemma}

\section{Proof of Theorem \ref{thm:main}}\label{sec3}
In this section, we give the proof of Theorem  \ref{thm:main}.
\begin{proof}[Proof of Theorem \ref{thm:main}]
 Let $K_0,K_1\in\mathcal K^n$ and $\Omega_i=\operatorname{int}K_i$, $i=0,1$. For $t\in[0,1]$, define
\begin{align}\label{eq:3.1}
K_t=(1-t)K_0+tK_1,\qquad
\Omega_t=\operatorname{int}K_t.
\end{align}
Let $u_i$ be the unique positive solution of the anisotropic torsion problem
\begin{align}\label{eq:3.2}
\begin{cases}
-\Delta_p^F u_i=1,&x\in\Omega_i, \\
u_i=0,&x\in\partial\Omega_i,
\end{cases}
\end{align}
for $i=0,1,t$. By Lemma \ref{lemaxl}, the functions
\begin{align}\label{eq:3.3}
v_i=u_i^{(p-1)/p}
\end{align}
are concave in $\Omega_i$, $i=0,1,t$.

Define the concavity function
\begin{align}\label{eq:3.4}
c(x,y)=v_t\big((1-t)x+ty\big)-\big[(1-t)v_0(x)+tv_1(y)\big],
\qquad x\in K_0,\ y\in K_1.
\end{align}
By Lemma \ref{lemhpf}, $u_i\in C^{1,\alpha}(K_i)$ and $u_i=0$ on $\partial K_i$. Hence $v_i\in C(K_i)$ and $c$ is well defined and continuous on the compact set $K_0\times K_1$.

Our goal is to prove that
\begin{align}\label{eq:3.5}
c(x,y)\geq0,\qquad\forall x\in K_0,\ y\in K_1.
\end{align}
By \eqref{eq:3.4}, this is equivalent to
\begin{align}\label{eq:3.6}
v_t\big((1-t)x+ty\big)\geq(1-t)v_0(x)+tv_1(y),\qquad\forall x\in K_0,\ y\in K_1.
\end{align}

If $t=0$, then $K_t=K_0$, $\Omega_t=\Omega_0$ and $u_t=u_0$ in \eqref{eq:3.4}, whence $c(x,y)=0$ for $x\in K_0$ and $y\in K_1$, thus \eqref{eq:3.5} is trivially true. Similarly, if $t=1$, then $K_t=K_1$, $\Omega_t=\Omega_1$ and $u_t=u_1$ in \eqref{eq:3.4}, whence $c(x,y)=0$  for $x\in K_0$ and $y\in K_1$, thus \eqref{eq:3.5} is also trivially true.

Therefore, we henceforth always assume that $t\in(0,1)$. In this case, $\bar z=(1-t)\bar x+t\bar y$ is a strict convex combination of points from $K_0$ and $K_1$ and hence lies in $K_t$. The minimum point $(\bar x,\bar y)$ of $c(x,y)$ must belong to one of the following three cases:
\begin{itemize}
   \item[(i)]$(\bar x,\bar y)\in\partial K_0\times\partial K_1$,
   \item[(ii)]$(\bar x,\bar y)\in(\partial K_0\times\Omega_1)\cup(\Omega_0\times\partial K_1),$
   \item[(iii)]$(\bar x,\bar y)\in\Omega_0\times\Omega_1$.
\end{itemize}
We shall prove in turn that in each of these three cases one has $c(\bar x,\bar y)\geq0$.

\noindent\textbf{Case (i): $(\bar x,\bar y)\in\partial K_0\times\partial K_1$.}

Let $c$ attain its minimum on $K_0\times K_1$ at $(\bar x,\bar y)$ and assume that
\begin{align*}
(\bar x,\bar y)\in\partial K_0\times\partial K_1.
\end{align*}
Since $u_0=0$ on $\partial\Omega_0=\partial K_0$ and $u_1=0$ on $\partial\Omega_1=\partial K_1$, we have
\begin{align}\label{eq:caes}
v_0(\bar x)=u_0(\bar x)^{(p-1)/p}=0,\qquad
v_1(\bar y)=u_1(\bar y)^{(p-1)/p}=0.
\end{align}
Define $\bar z=(1-t)\bar x+t\bar y$. From $K_t=(1-t)K_0+tK_1$ and $\bar x\in K_0,\ \bar y\in K_1$, it follows that $\bar z\in K_t$. Since $u_t\geq0$ on $K_t$, we obtain
\begin{align}\label{eq:ca2}
v_t(\bar z)=u_t(\bar z)^{(p-1)/p}\geq0.
\end{align}
Combining \eqref{eq:caes} and \eqref{eq:ca2} yields
\begin{align*}
c(\bar x,\bar y)
=v_t(\bar z)-\big[(1-t)v_0(\bar x)+tv_1(\bar y)\big]
=v_t(\bar z)\geq0.
\end{align*}
Hence the minimum is nonnegative, that is,
\begin{align*}
c(x,y)\geq0,\qquad\forall x\in K_0,\ y\in K_1.
\end{align*}
This completes the proof of Case (i).

\noindent\textbf{Case (ii): $(\bar x,\bar y)\in(\partial K_0\times\Omega_1)\cup(\Omega_0\times\partial K_1)$.}

By Lemma \ref{lemhpf}, we have
\begin{align}\label{eq:4.5}
u_0\in C^{1,\alpha}(\overline\Omega_0),\qquad
u_0>0\ \text{in }\Omega_0,\qquad
\frac{\partial u_0}{\partial n}<0\quad\text{on }\partial\Omega_0.
\end{align}
In particular, at $\bar x$,
\begin{align}\label{eq:4.6}
\frac{\partial u_0}{\partial n}(\bar x)=-c_0<0,\qquad c_0>0.
\end{align}
Since $u_0\in C^{1,\alpha}(\overline\Omega_0)$, the derivative $\partial u_0/\partial n$ is continuous near $\bar x$. Taking $\varepsilon=c_0/2$, there exists $\delta>0$ such that for every $x\in\overline\Omega_0$ with $|x-\bar x|<\delta$,
$$
\left|\frac{\partial u_0}{\partial n}(x)-\frac{\partial u_0}{\partial n}(\bar x)\right|<\frac{c_0}{2},
$$
hence
\begin{align}\label{eq:4.7}
\frac{\partial u_0}{\partial n}(x)\leq-\frac{c_0}{2}<0.
\end{align}

Let $r,s\in(-\delta,0)$, $x_s=\bar x+sn\in\Omega_0$,  then
\begin{align*}
u_0(x_s)=\int_0^s\frac{\partial u_0}{\partial n}(\bar x+rn) dr.
\end{align*}
By \eqref{eq:4.7},  we obtain
\begin{align*}
\frac{\partial u_0}{\partial n}(\bar x+rn)\leq-\frac{c_0}{2}<0.
\end{align*}
Thus,
\begin{align*}
u_0(x_s)\geq\int_0^s\left(-\frac{c_0}{2}\right)dr=\frac{c_0}{2}|s|.
\end{align*}
On the other hand, since $\partial u_0/\partial n$ is bounded near $\bar x$, there exists $C_1>0$ such that $u_0(x_s)\leq C_1|s|$. Therefore,
\begin{align}\label{eq:4.13}
\frac{c_0}{2}|s|\leq u_0(x_s)\leq C_1|s|, \qquad s\in(-\delta,0).
\end{align}

Since $v_0(x_s)=u_0^{(p-1)/p}(x_s)$ in $\Omega_0$,  taking $x=x_s$ and using \eqref{eq:4.7}, from \eqref{eq:4.13}, we obtain
\begin{align*}
\frac{\partial v_0}{\partial n}(x_s)
&=\frac{p-1}{p}u_0(x_s)^{-1/p}\frac{\partial u_0}{\partial n}(x_s)\\
&\leq\frac{p-1}{p}\big(C_1|s|\big)^{-1/p}
\left(-\frac{c_0}{2}\right)\\
&=-\frac{p-1}{p}\frac{c_0}{2}(C_1)^{-1/p}|s|^{-1/p}.
\end{align*}
Since $p>1$, we have $|s|^{-1/p}\to+\infty$ as $s\to0^-$. Hence
\begin{align}\label{eq:4.18}
\lim_{s\to0^-}\frac{\partial v_0}{\partial n}(\bar x+sn)=-\infty.
\end{align}

Let $\delta>0$, $s\in(-\delta,0)$, suppose $(\bar x,\bar y)\in\partial K_0\times\Omega_1$ is a global minimum point of $c(x,y)$ and set $\bar z=(1-t)\bar x+t\bar y\in\Omega_t$. Define
$$
\phi(s)=c(\bar x+sn,\bar y+sn).
$$
From this, we deduce
\begin{align}\label{eq:4.22}
\phi'(s)=\big\langle\nabla v_t(\bar z+sn),n\big\rangle-(1-t)\frac{\partial v_0}{\partial n}(\bar x+sn)-t\big\langle\nabla v_1(\bar y+sn),n\big\rangle.
\end{align}
By \eqref{eq:4.18} and since the remaining two terms in \eqref{eq:4.22} remain bounded as $s\to0^-$, we obtain
\begin{align}\label{eq:4.25}
\lim_{s\to0^-}\phi'(s)=+\infty.
\end{align}
On the other hand, since $(\bar x,\bar y)$ is a global minimum point, $\phi(s)\geq\phi(0)$ and hence
$$
\phi'(0^-)=\lim_{s\to0^-}\frac{\phi(s)-\phi(0)}{s}\leq0,
$$
which contradicts \eqref{eq:4.25}. Consequently, Case (ii) cannot occur with $c(\bar x,\bar y)<0$.

\noindent\textbf{Case (iii): $(\bar x,\bar y)\in\Omega_0\times\Omega_1$.}

Suppose $c(x,y)$ attains its global minimum at $(\bar x,\bar y)$ and
\begin{align}\label{eq:4.16b}
c(\bar x,\bar y)<0.
\end{align}
Since $(\bar x,\bar y)\in\Omega_0\times\Omega_1$, there exists $\delta_0>0$ such that
\begin{align*}
(\bar x,\bar y)\in\Omega_{0,\delta_0}\times\Omega_{1,\delta_0},
\end{align*}
where
\begin{align*}
\Omega_{i,\delta}=\{x\in\Omega_i:\operatorname{dist}(x,\partial\Omega_i)>\delta\}.
\end{align*}
Fix $\delta\in(0,\delta_0)$. Then
\begin{align}\label{eq:4.18b}
(\bar x,\bar y)\in\Omega_{0,\delta}\times\Omega_{1,\delta}.
\end{align}
Moreover, by convexity of the Minkowski sum, $(1-t)\Omega_{0,\delta}+t\Omega_{1,\delta}\subset\Omega_{t,\delta}$. In particular, $\bar z=(1-t)\bar x+t\bar y\in\Omega_{t,\delta}$.

By Lemma \ref{lemhsy}, there exists a family of functions $u_{i,\epsilon}$ satisfying the required properties for $0<\epsilon<\epsilon_\delta$. Define
\begin{align}\label{eq:4.27b}
c_\epsilon(x,y)=v_{t,\epsilon}\big((1-t)x+ty\big)
-\big[(1-t)v_{0,\epsilon}(x)+tv_{1,\epsilon}(y)\big],
\qquad (x,y)\in K_{0,\delta}\times K_{1,\delta}.
\end{align}
As $\epsilon\to0^+$,
\begin{align}\label{eq:4.28b}
c_\epsilon(x,y)\to c(x,y)
\quad\text{uniformly on }K_{0,\delta}\times K_{1,\delta}.
\end{align}
From \eqref{eq:4.16b} and \eqref{eq:4.18b}, $c(\bar x,\bar y)<0$. By uniform convergence, there exists $\epsilon_0>0$ such that for all $0<\epsilon<\epsilon_0$,
\begin{align*}
\min_{(x,y)\in K_{0,\delta}\times K_{1,\delta}}c_\epsilon(x,y)\leq c_\epsilon(\bar x,\bar y)< \frac{c(\bar x,\bar y)}{2}<0.
\end{align*}
Thus $c_\epsilon$ attains a negative global minimum on the compact set $K_{0,\delta}\times K_{1,\delta}$. Denote a minimizer by $(\bar x_\epsilon,\bar y_\epsilon)\in K_{0,\delta}\times K_{1,\delta}$, so that
\begin{align}\label{eq:4.31b}
c_\epsilon(\bar x_\epsilon,\bar y_\epsilon)
=\min_{(x,y)\in K_{0,\delta}\times K_{1,\delta}}c_\epsilon(x,y)<0.
\end{align}

We claim that $(\bar x_\epsilon,\bar y_\epsilon)$ cannot lie in the interior $\Omega_{0,\delta}\times\Omega_{1,\delta}$. Indeed, if it did, then $c_\epsilon(\bar x_\epsilon,\bar y_\epsilon)<0$ would be an interior negative minimum, contradicting Lemma \ref{lemsfa}. Therefore
\begin{align}\label{eq:4.32b}
(\bar x_\epsilon,\bar y_\epsilon)\in\partial\big(K_{0,\delta}\times K_{1,\delta}\big).
\end{align}
That is,
\begin{align*}
(\bar x_\epsilon,\bar y_\epsilon)\in\big(\partial K_{0,\delta}\times K_{1,\delta}\big)\cup\big(K_{0,\delta}\times\partial K_{1,\delta}\big).
\end{align*}
From \eqref{eq:4.31b} and \eqref{eq:4.32b},
\begin{align}\label{eq:4.34b}
\min_{(x,y)\in K_{0,\delta}\times K_{1,\delta}}c_\epsilon(x,y)=c_\epsilon(\bar x_\epsilon,\bar y_\epsilon)=\min_{(x,y)\in\partial(K_{0,\delta}\times K_{1,\delta})}c_\epsilon(x,y)<0.
\end{align}
By the uniform convergence \eqref{eq:4.28b}, $c_\epsilon$ converges uniformly to $c$ on $K_{0,\delta}\times K_{1,\delta}$. Hence
\begin{align*}
\lim_{\epsilon\to0^+}\min_{(x,y)\in K_{0,\delta}\times K_{1,\delta}}c_\epsilon(x,y)
=\min_{(x,y)\in K_{0,\delta}\times K_{1,\delta}}c(x,y),
\end{align*}
\begin{align*}
\lim_{\epsilon\to0^+}\min_{(x,y)\in\partial(K_{0,\delta}\times K_{1,\delta})}c_\epsilon(x,y)
=\min_{(x,y)\in\partial(K_{0,\delta}\times K_{1,\delta})}c(x,y).
\end{align*}
Thus
\begin{align}\label{eq:4.37b}
\min_{(x,y)\in K_{0,\delta}\times K_{1,\delta}}c(x,y)
=\min_{(x,y)\in\partial(K_{0,\delta}\times K_{1,\delta})}c(x,y)
=c(\bar x,\bar y)<0.
\end{align}
Now let $\delta\to0^+$. By convexity and compactness of $K_0$ and $K_1$, the boundaries $\partial(K_{0,\delta}\times K_{1,\delta})$ approach
$\partial(K_0\times K_1)$. Since $c$ is uniformly continuous on the compact set $K_0\times K_1$, it follows that
\begin{align*}
\lim_{\delta\to0^+}
\min_{(x,y)\in\partial(K_{0,\delta}\times K_{1,\delta})}c(x,y)
=\min_{(x,y)\in\partial(K_0\times K_1)}c(x,y).
\end{align*}
Combining this limit with \eqref{eq:4.37b} gives
\begin{align}\label{eq:4.41b}
\min_{(x,y)\in\partial(K_0\times K_1)}c(x,y)
=c(\bar x,\bar y)<0.
\end{align}
By compactness, the minimum on $\partial(K_0\times K_1)$ is attained. Since $c(\bar x,\bar y)$ is the global minimum on $K_0\times K_1$, \eqref{eq:4.41b} shows that a negative global minimum is attained on $\partial(K_0\times K_1)$. This contradicts Cases (i) and (ii). Therefore, Case (iii) cannot occur with $c(\bar x,\bar y)<0$.

From the discussion of Cases (i), (ii) and (iii),  since $(\bar x,\bar y)$ is the global minimum point of $c$ on $K_0\times K_1$, it follows that
\begin{align}
c(x,y)\geq0,\qquad\forall x\in K_0,\ y\in K_1.
\end{align}

Next, we remove the regularity assumptions on $\partial K_0$ and $\partial K_1$. For any $K\in\mathcal K^n$, let $\Omega=\operatorname{int}K$ and let $u\in W_0^{1,p}(\Omega)$ be the unique weak solution of the anisotropic problem \eqref{Eq:patr} with weak formulation \eqref{eq:sofrfp}. Since $\Omega$ is the interior of a convex body, there exists a sequence of open sets $\{\Omega_j\}_{j\in\mathbb N}$ with $C^2$ boundary such that
\begin{align}
\overline{\Omega_j}\subset \Omega_{j+1}, \qquad \bigcup_{j=1}^{+\infty}\Omega_j=\Omega.
\end{align}
For each $j\in\mathbb N$, there exists a unique function $u_j\in W_0^{1,p}(\Omega_j)$ solving \eqref{Eq:patr} in $\Omega_j$,
equivalently, $u_j$ minimizes the functional
\begin{align}\label{eq:A44}
J_{\Omega_j}(v)=\frac1p\int_{\Omega_j}F^p(\nabla v) dx-\int_{\Omega_j}v dx,\qquad v\in W_0^{1,p}(\Omega_j).
\end{align}
Since $F^p$ is strictly convex and $F(\xi)\geq a|\xi|$, the functional $J_{\Omega_j}$ is strictly convex and coercive on $W_0^{1,p}(\Omega_j)$, so its minimizer exists and is unique.

We extend $u_j$ by zero to $\Omega\setminus\Omega_j$, namely
\begin{align*}
\tilde u_j(x)=
\begin{cases}
u_j(x), & x\in\Omega_j,\\
0, & x\in\Omega\setminus\Omega_j,
\end{cases}
\end{align*}
then $\tilde u_j\in W_0^{1,p}(\Omega)$. For convenience, we shall still denote $\tilde u_j$ by $u_j$ in what follows.

By the minimality of $u$ in $\Omega$ and since $u_j\in W_0^{1,p}(\Omega)$, we have
\begin{align}\label{eq:A48}
J_\Omega(u)\leq J_{\Omega_j}(u_j), \qquad \forall j\in\mathbb N.
\end{align}
We now convert \eqref{eq:A48} into an energy inequality. Taking the test function in \eqref{eq:sofrfp} as $u$ and $u_j$ themselves and combining with \eqref{eq:oiec}, we have
\begin{align}\label{eq:A53}
\int_\Omega F^p(\nabla u) dx=\int_\Omega u dx,\qquad\int_{\Omega_j} F^p(\nabla u_j) dx=\int_{\Omega_j} u_j dx.
\end{align}
Substituting \eqref{eq:A53} into \eqref{eq:A48}, since $u_j$ is extended by zero outside $\Omega_j$, we get
\begin{align}\label{eq:ospd}
\int_{\Omega_j} F^p(\nabla u_j) dx=\int_{\Omega} F^p(\nabla u_j) dx\leq\int_\Omega F^p(\nabla u) dx=:M<\infty.
\end{align}
From this, by \eqref{Eq:FPTR} and \eqref{Eq:Fyjd}, we have
\begin{align*}
a^p\int_{\Omega} |\nabla u_j|^p dx\leq\int_{\Omega} F^p(\nabla u_j) dx\leq M,
\end{align*}
and therefore
\begin{align*}
\int_{\Omega}|\nabla u_j|^p dx\leq\frac{M}{a^p}.
\end{align*}
Applying the Poincar\'e inequality to $u_j\in W_0^{1,p}(\Omega)$, there exists a constant $C>0$ such that
\begin{align*}
\int_\Omega |u_j|^p dx\leq C\int_\Omega |\nabla u_j|^p dx \leq C\frac{M}{a^p}.
\end{align*}
Consequently,
\begin{align*}
\|u_j\|_{W_0^{1,p}(\Omega)}^p=
\int_\Omega |u_j|^p dx+\int_\Omega |\nabla u_j|^p dx\leq (C+1)\frac{M}{a^p}.
\end{align*}
Thus
\begin{align}\label{eq:A60}
\|u_j\|_{W_0^{1,p}(\Omega)}\leq\left((C+1)\frac{M}{a^p}\right)^{1/p}.
\end{align}
This proves that the sequence $u_j$ is bounded in $W_0^{1,p}(\Omega)$.

By the boundedness \eqref{eq:A60}, there exist a subsequence, still denoted by $u_j$ and a function $\tilde u\in W_0^{1,p}(\Omega)$ such that $u_j\rightharpoonup \tilde u$ in $W_0^{1,p}(\Omega)$, then
\begin{align}\label{eq:A62}
u_j\rightharpoonup \tilde u\quad\text{in }L^p(\Omega),\qquad\nabla u_j\rightharpoonup \nabla \tilde u\quad\text{in }L^p(\Omega,\mathbb{R}^n).
\end{align}

Let $\phi \in C_c^\infty(\Omega)$. Since $\{\Omega_j\}$ exhausts $\Omega$, for sufficiently large $j$, $\operatorname{supp}\phi \subset \Omega_j$. Thus, $\phi$ is an admissible competitor for $J_{\Omega_j}$ and
$$
 J_\Omega(u_j) = J_{\Omega_j}(u_j) \leq J_{\Omega_j}(\phi) = J_\Omega(\phi). 
$$
By the convexity of $F^p$, the gradient integral is weakly lower semicontinuous, while the linear functional $w \mapsto \int_\Omega w dx$ is weakly continuous. Hence,
$$
 J_\Omega(\widetilde{u}) \leq \liminf_{j\to\infty} J_\Omega(u_j) \leq J_\Omega(\phi). 
$$
Furthermore, $J_\Omega$ is continuous with respect to the strong topology of $W_0^{1,p}(\Omega)$. Indeed, by the norm properties of $F$, $|F(\xi) - F(\eta)| \leq F(\xi - \eta) \leq b|\xi - \eta|$. Thus, $w_k \to w$ in $W_0^{1,p}(\Omega)$ implies $F(\nabla w_k) \to F(\nabla w)$ in $L^p(\Omega)$, yielding $J_\Omega(w_k) \to J_\Omega(w)$. By the density of $C_c^\infty(\Omega)$ in $W_0^{1,p}(\Omega)$, we deduce that
$$
 J_\Omega(\widetilde{u}) \leq J_\Omega(w) \quad \text{for all } w \in W_0^{1,p}(\Omega). 
$$
Therefore, $\widetilde{u}$ is a minimizer of $J_\Omega$. By uniqueness, $\widetilde{u} = u$. 

The same argument applies to every weakly convergent subsequence of $\{u_j\}$. Since $\{u_j\}$ is bounded in the reflexive space $W_0^{1,p}(\Omega)$, every subsequence has a further weakly convergent subsequence, whose limit must be $u$. It follows that the entire sequence satisfies
\begin{align}\label{eq:wod}
u_j\rightharpoonup u
\qquad\text{in }W_0^{1,p}(\Omega),
\end{align}
thus
\begin{align*}
\int_\Omega F^p(\nabla u) dx\leq\liminf_{j\to\infty}\int_\Omega F^p(\nabla u_j) dx.
\end{align*}
From this and \eqref{eq:ospd}, we obtain
\begin{align*}
\int_\Omega F^p(\nabla u) dx\leq\liminf_{j\to\infty}\int_\Omega F^p(\nabla u_j) dx\leq\limsup_{j\to\infty}\int_\Omega F^p(\nabla u_j) dx\leq\int_\Omega F^p(\nabla u) dx.
\end{align*}
Therefore,
\begin{align}\label{eq:A71}
\lim_{j\to\infty}\int_\Omega F^p(\nabla u_j) dx=\int_\Omega F^p(\nabla u) dx.
\end{align}
We now upgrade the weak convergence to strong convergence. We use the strict convexity and $p$-homogeneity of $F^p$. From \eqref{eq:wod}, we have $\frac{\nabla u_j + \nabla u}{2} \rightharpoonup \nabla u$ in $L^p(\Omega, \mathbb{R}^n)$. Thus, by weak lower semicontinuity, convexity and \eqref{eq:A71}, we get
\begin{align*}
\int_\Omega F^p(\nabla u) dx &\leq \liminf_{j\to\infty} \int_\Omega F^p\left(\frac{\nabla u_j + \nabla u}{2}\right) dx \\ &\leq \limsup_{j\to\infty} \int_\Omega F^p\left(\frac{\nabla u_j + \nabla u}{2}\right) dx \\ &\leq \lim_{j\to\infty} \frac{1}{2}\left( \int_\Omega F^p(\nabla u_j) dx + \int_\Omega F^p(\nabla u) dx \right) \\ &= \int_\Omega F^p(\nabla u) dx. 
\end{align*}
Therefore,
\begin{align}\label{eqsxscds}
 \lim_{j\to\infty} \int_\Omega \left[ \frac{F^p(\nabla u_j) + F^p(\nabla u)}{2} - F^p\left(\frac{\nabla u_j + \nabla u}{2}\right) \right] dx = 0.
\end{align}
For any $0<\varepsilon<1$, there exists a constant $C_\varepsilon>0$ such that for all $\xi, \eta \in \mathbb{R}^n$,
\begin{align}\label{eq1sxds}
 |\xi - \eta|^p \leq \varepsilon \bigl(|\xi|^p + |\eta|^p\bigr) + C_\varepsilon \left[ \frac{F^p(\xi) + F^p(\eta)}{2} - F^p\left(\frac{\xi + \eta}{2}\right) \right].
\end{align}
To prove this, we first consider the case $|\xi|^p + |\eta|^p = 1$. If $|\xi - \eta|^p < \varepsilon$, the inequality holds immediately since the bracketed term is non-negative. On the compact set
$$\left\{ (\xi, \eta) \in \mathbb{R}^n \times \mathbb{R}^n : |\xi|^p + |\eta|^p = 1, \quad |\xi - \eta|^p \geq \varepsilon \right\}, $$
by the strict convexity of $F^p$, the continuous function $\frac{F^p(\xi) + F^p(\eta)}{2} - F^p\left(\frac{\xi + \eta}{2}\right)$ attains a strictly positive minimum. Moreover, $|\xi - \eta|^p \leq 2^{p-1}(|\xi|^p + |\eta|^p) = 2^{p-1}$. Hence, we can choose $C_\varepsilon > 0$ such that \eqref{eq1sxds} holds on this compact set. For general $(\xi, \eta) \neq (0,0)$, we normalize $\xi, \eta$ by dividing by $(|\xi|^p + |\eta|^p)^{1/p}$ and use the $p$-homogeneity of $F^p$ to obtain \eqref{eq1sxds}, the case $\xi = \eta = 0$ is trivial.

Substituting $\xi = \nabla u_j(x)$ and $\eta = \nabla u(x)$ into \eqref{eq1sxds} and integrating, we obtain
\begin{align*} \int_\Omega |\nabla u_j - \nabla u|^p dx &\leq \varepsilon \left( \int_\Omega |\nabla u_j|^p dx + \int_\Omega |\nabla u|^p dx \right) \\ &\quad + C_\varepsilon \int_\Omega \left[ \frac{F^p(\nabla u_j) + F^p(\nabla u)}{2} - F^p\left(\frac{\nabla u_j + \nabla u}{2}\right) \right] dx. \end{align*}
From this, fixing $\varepsilon$ and letting $j \to \infty$, by \eqref{eqsxscds}, \eqref{Eq:Fyjd} and \eqref{eq:ospd}, we get
$$\limsup_{j\to\infty} \int_\Omega |\nabla u_j - \nabla u|^p dx \leq \frac{2\varepsilon}{a^p} \int_\Omega F^p(\nabla u) dx.$$
Letting $\varepsilon \to 0$, therefore
\begin{align}\label{eq:A76}
\nabla u_j\to \nabla u\qquad\text{in }L^p(\Omega,\mathbb{R}^n).
\end{align}
By the Poincar\'e inequality again,
$$\int_\Omega |u_j-u|^p dx\leq C\int_\Omega |\nabla u_j-\nabla u|^p dx\to 0,$$
so that
\begin{align}\label{eq:A78}
u_j\to u\qquad\text{in }L^p(\Omega).
\end{align}
Combining \eqref{eq:A76} and \eqref{eq:A78}, we conclude that $u_j\to u$ in $W_0^{1,p}(\Omega)$.

In particular, $u_j$ converges almost everywhere in $\Omega$, moreover, set $v_j(x)=u_j(x)^{(p-1)/p}$, then $v_j$ converges almost everywhere in $\Omega$. Since both $v$ and $v_j$ are concave functions, we obtain pointwise convergence in $\Omega$ and uniform convergence on compact subsets of $\Omega$.

Given $K_0,K_1\in\mathcal{K}^n$, let $\Omega_{0,j}$ and $\Omega_{1,j}$ be two sequences of open sets constructed as above, approximating the interiors of $K_0$ and $K_1$, respectively and set
$$
\Omega_{t,j}=(1-t)\Omega_{0,j}+t\Omega_{1,j}.
$$

Let $u_{i,j}$, $i=0,1,t$, be the solution of problem \eqref{Eq:patr} in $\Omega_{i,j}$ and let $v_{i,j}=u_{i,j}^{(p-1)/p}$. For $x\in\Omega_{0,j}$ and $y\in\Omega_{1,j}$, let $z=(1-t)x+ty\in\Omega_{t,j}$. Based on the fact that \eqref{eq:3.6} holds in the case of smooth boundaries, we obtain
$$
v_{t,j}(z)\geq(1-t)v_{0,j}(x)+tv_{1,j}(y).
$$
As $j\to+\infty$, for $i=0,1,t$, we have $u_{i,j}\to u_i$ locally uniformly in $\Omega_i$, where $u_i$ is the solution of problem \eqref{Eq:patr} in $\Omega_i$. Letting $j\to+\infty$, we obtain \eqref{eq:3.6}.

For $x\in\Omega_0$ and $y\in\Omega_1$,
\eqref{eq:3.6} and the weighted arithmetic-geometric
mean inequality give
$$
\begin{aligned}
u_t((1-t)x+ty)^{(p-1)/p}
&\ge(1-t)u_0(x)^{(p-1)/p}+tu_1(y)^{(p-1)/p}\\
&\geq u_0(x)^{(1-t)(p-1)/p}u_1(y)^{t(p-1)/p}.
\end{aligned}
$$
Thus
$$
u_t((1-t)x+ty)\geq u_0(x)^{1-t}u_1(y)^t.
$$
Extend all three functions by zero to $\mathbb{R}^n$. If either $x\notin\Omega_0$ or $y\notin\Omega_1$, the right-hand side vanishes, so the multiplicative inequality holds for all $x,y\in\mathbb{R}^n$. Lemma \ref{lemPLI} therefore yields
$$
\int_{\Omega_t}u_t dx
\ge\left(\int_{\Omega_0}u_0 dx\right)^{1-t}
\left(\int_{\Omega_1}u_1 dx\right)^t.
$$
By \eqref{Eq:FPTR}, we obtain $\tau_{F,p}(K_i)=\int_{\Omega_i}u_i dx$. Therefore,
\begin{align}\label{eq:6.6}
\tau_{F,p}(K_t)\geq\tau_{F,p}(K_0)^{1-t}\tau_{F,p}(K_1)^t.
\end{align}

In particular, from \eqref{eq:6.6}, we deduce
\begin{align}\label{eqddpse}
\tau_{F,p}(K_t)\geq\min\{\tau_{F,p}(K_0),\tau_{F,p}(K_1)\}.
\end{align}

Let $\alpha=n+\frac{p}{p-1}$, 
\begin{align}\label{eq:cxqxs}
 K_0'=\frac{K_0}{[\tau_{F,p}(K_0)]^{1/\alpha}},\quad K_1'=\frac{K_1}{[\tau_{F,p}(K_1)]^{1/\alpha}},  
\quad
t'=\frac{t[\tau_{F,p}(K_1)]^{1/\alpha}}{(1-t)[\tau_{F,p}(K_0)]^{1/\alpha}+t[\tau_{F,p}(K_1)]^{1/\alpha}},
\end{align}
By \eqref{eq:qcx}, we have
\begin{align}\label{eqodps}
\tau_{F,p}(K_0')=\tau_{F,p}(K_1')=1.
\end{align}
By \eqref{eqddpse},
\begin{align}\label{eq:7.2}
\tau_{F,p}((1-t')K_0'+t'K_1')\geq1.
\end{align}
Since
$$
K'_{t'}=(1-t')K_0'+t'K_1'=\frac{(1-t)K_0+tK_1}{(1-t)[\tau_{F,p}(K_0)]^{1/\alpha}+t[\tau_{F,p}(K_1)]^{1/\alpha}}.
$$
Using \eqref{eq:qcx},
$$
\tau_{F,p}\left(\frac{K_t}{(1-t)\tau_{F,p}(K_0)^{1/\alpha}+t\tau_{F,p}(K_1)^{1/\alpha}}\right)\geq1.
$$
That is,
$$
\frac{\tau_{F,p}(K_t)}{\left[(1-t)\tau_{F,p}(K_0)^{1/\alpha}+t\tau_{F,p}(K_1)^{1/\alpha}\right]^\alpha}
\geq1.
$$
Therefore,
\begin{align}\label{eq:7.3}
\tau_{F,p}(K_t)^{1/\alpha}\geq(1-t)\tau_{F,p}(K_0)^{1/\alpha}+t\tau_{F,p}(K_1)^{1/\alpha}.
\end{align}

Finally, we characterize equality in \eqref{eq:7.3}. If equality holds in \eqref{eq:7.3}, then
\begin{align}\label{eq:sdew}
\tau_{F,p}(K_t)^{1/\alpha}=(1-t)\tau_{F,p}(K_0)^{1/\alpha}+t\tau_{F,p}(K_1)^{1/\alpha}.
\end{align}
By \eqref{eq:cxqxs} and \eqref{eqodps}, we obtain
\begin{align}\label{eq:sdew1}
\tau_{F,p}\bigl((1-t')K_0'+t'K_1'\bigr)=\frac{\tau_{F,p}(K_t)}{\left[(1-t)\tau_{F,p}(K_0)^{1/\alpha}+t\tau_{F,p}(K_1)^{1/\alpha}\right]^\alpha}=1.
\end{align}

Let $f=u_{K_0'}$, $g=u_{K_1'}$ and $h=u_{K_{t'}'}$, where, for $i=0,1,t'$, $u_{K_i'}$ denotes the unique weak solution of \eqref{Eq:patr} in $\operatorname{int}K_i'$, extended by zero to $\mathbb{R}^n$. By \eqref{eqodps}, \eqref{eq:sdew1} and \eqref{Eq:FPTR}, it follows that
\begin{align}\label{eqdps}
\int_{\mathbb{R}^n}f dx=\int_{\mathbb{R}^n}g dx=\int_{\mathbb{R}^n}h dx=1.
\end{align}
For $x\in\operatorname{int}K_0'$ and $y\in\operatorname{int}K_1'$, \eqref{eq:3.6} and the weighted arithmetic-geometric mean inequality give
\begin{align*}
h((1-t')x+t'y)^{(p-1)/p}&\geq(1-t')f(x)^{(p-1)/p}+t'g(y)^{(p-1)/p}\\
&\geq f(x)^{(1-t')(p-1)/p}g(y)^{t'(p-1)/p},
\end{align*}
thus
$$h((1-t')x+t'y)\geq f(x)^{1-t'}g(y)^{t'}.$$
From \eqref{eqdps}, we get
$$\int_{\mathbb{R}^n}h dx=\left(\int_{\mathbb{R}^n}f dx\right)^{1-t'}\left(\int_{\mathbb{R}^n}g dx\right)^{t'}=1.$$
Thus the Pr\'ekopa-Leindler inequality indeed holds with equality for these normalized functions.

The normalization \eqref{eqdps} gives $a=\frac{\int_{\mathbb{R}^n}f dx}{\int_{\mathbb{R}^n}g dx}=1$. The equality characterization in Lemma \ref{lemPLI} therefore provides a log-concave function $\psi$ and a vector $w\in\mathbb{R}^n$ such that 
\begin{itemize}
    \item[(b1)] $h(x) = \psi(x)$ for a.e. $x$ and $h(x) \geq \psi(x)$ for $x \in \operatorname{int}\operatorname{supp} \psi$,
    \item[(b2)] $f(x) =  \psi(x +  t'  w)$  for a.e. $x$ and $f(x) \leq \psi(x +  t'  w)$ for $x \in \mathbb{R}^n$,
    \item[(b3)] $g(x) = \psi(x - (1- t' )w)$  for a.e. $x$ and $g(x) \leq \psi(x - (1- t' )w)$ for each $x \in \mathbb{R}^n$.
\end{itemize}
Replacing $x$ by $x+w$ in (b3) and using the fact that translations preserve null sets, we get
$$
g(x+w)=\psi(x+w-(1-t')w)=\psi(x+t'w) \quad\text{for a.e. }x.
$$
Comparing with (b2), we obtain
\begin{align}\label{eq:eo9}
f(x)=g(x+w)\quad\text{for a.e. }x\in\mathbb{R}^n.
\end{align}

The function $f$ is positive in $\operatorname{int}K_0'$ and vanishes outside $K_0'$ and $g$ is positive in $\operatorname{int}K_1'$ and vanishes outside $K_1'$. Suppose, for contradiction, that some $x\in\operatorname{int}K_0'$ satisfies $x+w\notin K_1'$. Since $K_1'$ is closed, there is $r>0$ such that $B_r(x)\subset\operatorname{int}K_0'$ and $B_r(x+w)\cap K_1'=\varnothing$. This contradicts \eqref{eq:eo9} on the positive measure set $B_r(x)$. Thus $\operatorname{int}K_0'+w\subset K_1'$. Taking closures gives
\begin{align}\label{eq:usc2}
K_0'+w\subset K_1'.
\end{align}

Similarly, \eqref{eq:eo9} can be rewritten as $g(x)=f(x-w)$ for a.e. $x$, which gives $K_1'-w\subset K_0'$, that is,
\begin{align}\label{eq:usc3}
K_1'\subset K_0'+w.
\end{align}
From \eqref{eq:usc2} and \eqref{eq:usc3}, we obtain $K_1'=K_0'+w$. By \eqref{eq:cxqxs}, we have
$$
\frac{K_1}{[\tau_{F,p}(K_1)]^{1/\alpha}}=\frac{K_0}{[\tau_{F,p}(K_0)]^{1/\alpha}}+w,
$$
i.e.,
$$
K_1=\left(\frac{\tau_{F,p}(K_1)}{\tau_{F,p}(K_0)}\right)^{1/\alpha}K_0+\tau_{F,p}(K_1)^{1/\alpha}w.
$$
This shows precisely that $K_0$ and $K_1$ are homothetic.

Conversely, if $K_0$ and $K_1$ are homothetic, then translation invariance and homogeneity of $\tau_{F,p}$ imply equality in \eqref{eq:7.3}.
\end{proof}


\begin{thebibliography}{99}
\bibitem{AGHL2022}
M. Akman, J. Gong, J. Hineman, Lewis and Vogel, \emph{The Brunn-Minkowski inequality and a Minkowski problem for nonlinear capacity}, Mem. Amer. Math. Soc., \textbf{275} (2022), 1354.

\bibitem{BCG2018}
C. Bianchini and G. Ciraolo, \emph{Wulff shape characterizations in overdetermined anisotropic elliptic problems}, Comm. Partial Differential Equations, \textbf{43} (2018), 5: 790-820.

\bibitem{BCS2018}
C. Bianchini, G. Ciraolo and P. Salani, \emph{Some overdetermined problems related to the anisotropic capacity}, J. Math. Anal. Appl., \textbf{465} (2018), 1: 211-219.

\bibitem{BMP2013}
M. Bianchini and P. Salani, \emph{Power concavity for solutions of nonlinear elliptic problems in convex domains}, Geometric Properties for Parabolic and Elliptic PDE's. Milano: Springer Milan, 2013, 35-48.

\bibitem{Borell1983} C. Borell, \emph{Capacitary inequalities of the Brunn-Minkowski type}, Math. Ann., \textbf{263},  (1983), 179-184.

\bibitem{Borell1985}
C. Borell, \emph{Greenian potentials and concavity}, Math. Ann., \textbf{272} (1985), 155-160.

\bibitem{BGM2018}
G. Buttazzo, S. Guarino Lo Bianco and M. Marini, \emph{Sharp estimates for the anisotropic torsional rigidity and the principal frequency}, J. Math. Anal. Appl., \textbf{457} (2018), 1153-1172.

\bibitem{CJL1996}
L. A. Caffarelli, D. Jerison and E. H. Lieb, \emph{On the case of equality in the Brunn-Minkowski inequality for capacity}, Adv. Math., \textbf{117} (1996), 193-207.

\bibitem{CD2020}
Z. Chen, Q. Dai, \emph{The $L_p$ Minkowski problem for torsion}, J. Math. Anal. Appl., \textbf{488} (2020), 1: 124060.

\bibitem{COA2005}
A. Colesanti, \emph{Brunn-Minkowski inequalities for variational functionals and related problems}, Adv. Math., \textbf{194} (2005), 105-140.

\bibitem{CCS2006}
A. Colesanti, P. Cuoghi and P. Salani, \emph{Brunn-Minkowski inequalities for two functionals involving the $p$-Laplace operator}, Appl. Anal., \textbf{85} (2006), 45-66.

\bibitem{CF2010}
A. Colesanti and M. Fimiani, \emph{The Minkowski problem for the torsional rigidity}, Indiana Univ. Math. J., \textbf{59} (2010), 1013-1039.

\bibitem{CQS2026}
A. Colesanti, L. Qin and P. Salani, \emph{Geometric properties of solutions to elliptic PDE's in Gauss space and related Brunn-Minkowski type inequalities}, Adv. Math., \textbf{489} (2026), 110827.

\bibitem{CS2003}
A. Colesanti and P. Salani, \emph{The Brunn-Minkowski inequality for $p$-capacity of convex bodies}, Math. Ann., \textbf{327} (2003), 459-479.

\bibitem{CF2024}
G. Crasta, I. Fragal\`a, \emph{Variational worn stones}, Arch. Ration. Mech. Anal., \textbf{248} (2024), 3: 48.

\bibitem{CFra2020}
G. Crasta and I. Fragal\`a, \emph{The Brunn-Minkowski inequality for the principal eigenvalue of fully nonlinear homogeneous elliptic operators}, Adv. Math., \textbf{359} (2020), 106855.

\bibitem{PDG2014}
F. Della Pietra and N. Gavitone, \emph{Sharp bounds for the first eigenvalue and the torsional rigidity related to some anisotropic operators}, Math. Nachr., \textbf{287} (2014), 194-209.

\bibitem{DGG2018}
F. Della Pietra, N. Gavitone and S. Guarino Lo Bianco, \emph{On functionals involving the torsional rigidity related to some classes of nonlinear operators}, J. Differential Equations, \textbf{265} (2018), 6424-6442.

\bibitem{GS2017}
D. Ghilli and P. Salani, \emph{Quantitative Borell-Brascamp-Lieb inequalities for power concave functions}, J. Convex Anal., \textbf{24} (2017), 3: 857-888.

\bibitem{GG1984}
M. Giaquinta and E. Giusti, \emph{Quasi-minima}, Ann. Inst. H. Poincar\'e Anal. Non Lin\'eaire, \textbf{1} (1984), 2: 79-107.

\bibitem{GT2001}
D. Gilbarg and N. S. Trudinger, \emph{Elliptic Partial Differential Equations of Second Order}, Classics in Mathematics, Springer-Verlag, Berlin, 2001.

\bibitem{HuJ2025}
J. Hu, \emph{The $L_p$-Brunn-Minkowski inequalities for variational functionals with $0\leq p<1$}, Calc. Var. Partial Differential Equations, \textbf{64} (2025), 8: Paper No. 218.

\bibitem{HuZh2023}
J. Hu and P. Zhang, \emph{The functional Orlicz-Brunn-Minkowski inequality for $q$-torsional rigidity}, Mathematika, \textbf{69} (2023), 4: 934-956.

\bibitem{LCHAO2025} C. Li, \emph{Minkowski problem of anisotropic $p$-torsional rigidity}, arXiv:2501.00687v3, 2025.

\bibitem{LiZhu2020}
N. Li and B. Zhu, \emph{The Orlicz-Minkowski problem for torsional rigidity}, J. Differential Equations, \textbf{269} (2020), 8549-8572.

\bibitem{LMX2010}
P. Liu, X.-N. Ma and L. Xu, \emph{A Brunn-Minkowski inequality for the Hessian eigenvalue in three-dimensional convex domain}, Adv. Math., \textbf{225} (2010), 3: 1616-1633.

\bibitem{MRSS2024}
S. Mosconi, G. Riey and M. Squassina, \emph{Concave solutions to Finsler $p$-Laplace type equations}, Discrete Contin. Dyn. Syst., \textbf{44} (2024), 12: 3669-3697.

\bibitem{SP2012}
P. Salani, \emph{Convexity of solutions and Brunn-Minkowski inequalities for Hessian equations in $\mathbb{R}^3$}, Adv. Math., \textbf{229} (2012), 3: 1924-1948.

\bibitem{Tolksdorf1984}
P. Tolksdorf, \emph{Regularity for a more general class of quasilinear elliptic equations}, J. Differential Equations, \textbf{51} (1984), 126-150.

\bibitem{WX2011}
G. Wang and C. Xia, \emph{A Brunn-Minkowski inequality for a Finsler-Laplacian}, Analysis, \textbf{31} (2011), 2: 103-115.

\bibitem{ZXZP20261} X. Zhao and P. Zhao, \emph{Flow by Gauss curvature to the Orlicz Minkowski problem for $q$-torsional rigidity}, J. Differential Equations, {\bf 454}, (2026), 113942.

\bibitem{ZXZP2026} X. Zhao and P. Zhao, \emph{The $p$-th dual Minkowski problem for the $k$-torsional rigidity corresponding to a $k$-Hessian equation}, J. Funct. Anal., {\bf 291}, (2026), 8: 111576.


\end{thebibliography}
\end{document}